\documentclass[11pt]{amsart} 

\usepackage{amsmath, amsthm, amscd, amsfonts, amssymb, enumerate, verbatim, newlfont, calc, graphicx, color}
\usepackage[bookmarksnumbered, colorlinks, plainpages]{hyperref}

\numberwithin{equation}{section}

\newtheorem{theorem}{Theorem}[section]
\newtheorem{lemma}[theorem]{Lemma}
\newtheorem{example}[theorem]{Example}
\newtheorem{corollary}[theorem]{Corollary}
\theoremstyle{remark}
\newtheorem{remark}[theorem]{Remark}

\newcommand{\Min}{\operatorname{Min}}
\newcommand{\rank}{\operatorname{rank}}
\newcommand{\Ftwo}{\mathbb{F}_2}
\newcommand{\N}{\mathbb{N}}

\newcommand{\av}{\mathbf{a}}
\newcommand{\vv}{\mathbf{v}}
\newcommand{\uu}{\mathbf{u}}
\newcommand{\one}{\mathbf{1}}

\begin{document}

\author[M. Nasernejad   and   J. T. Toledo]{Mehrdad  Nasernejad$^{1,2,*}$  and   Jonathan T.  Toledo$^{3}$}
 \title[An augmented-rank criterion for normally torsion-freeness]{An augmented-rank criterion for normally torsion-freeness of square-free monomial ideals}
\thanks{$^*$Corresponding author}
\thanks{E-mail addresses:  m$\_$nasernejad@yahoo.com  and  jonathan.toledo@infotec.mx}  
\maketitle
 \begin{center}
{\it
$^{1}$Univ. Artois, UR 2462, Laboratoire de Math\'{e}matique de  Lens (LML),   F-62300 Lens, France \\ 
$^{2}$Universit\'e  Caen Normandie, ENSICAEN, CNRS, Normandie Univ, GREYC UMR  6072, F-14000  Caen,  France\\
$^{3}$INFOTEC Centro de investigaci\'{o}n e innovaci\'{o}n en informaci\'{o}n  y comunicaci\'{o}n, Ciudad de M\'{e}xico,14050, M\'{e}xico
}
\end{center}

\vspace{0.4cm}

\begin{abstract}
Let $I$ be a nonzero proper square-free monomial ideal in
$R=K[x_1,\ldots,x_n]$. Let $A$ be the exponent matrix of its minimal
monomial generators, and let $\widetilde A$ be obtained by appending a row
of ones to the reduction of $A$ modulo $2$. Put
$r=\rank_{\Ftwo}(\widetilde A)$. We prove that the equality of ordinary
and symbolic powers up to $\lceil r/2\rceil$ already implies their
equality in every positive degree. In particular, it is enough to check
the equality up to $\lceil(n+1)/2\rceil$. This gives an unconditional
version of the finite-test implication stated conditionally in a remark
of Hà and Morey \cite{HaMorey2010}, and refines the generator-number bound of Montaño and
Núñez-Betancourt \cite{MontanoNunezBetancourt2021}. The proof is based on a rounding lemma for sums of
square-free exponent vectors and the splitting criterion for symbolic
powers.
\end{abstract}

\maketitle

\section{Introduction}

Let $R=K[x_1,\ldots,x_n]$ be a polynomial ring over a field $K$, and let
$I\subset R$ be a nonzero proper square-free monomial ideal. For every
positive integer $t$, its $t$-th symbolic power is
\[
 I^{(t)}=\bigcap_{\mathfrak p\in\Min(I)}\mathfrak p^t.
\]
Recall that $I$ is called \emph{normally torsion-free} if $\operatorname{Ass}(R/I^t) \subseteq \operatorname{Ass}(R/I)$ 
for every $t\geq 1.$ 
For square-free monomial ideals, this is equivalent to
$I^t=I^{(t)}$ for every $t\geq1$; see
\cite[Theorem~1.4.6]{HerzogHibi2011}.

The study of normally torsion-free square-free monomial ideals
has a strong connection with combinatorial structures,
particularly graphs and hypergraphs. A classical result of
Simis, Vasconcelos, and Villarreal establishes that the edge
ideal of a finite simple graph is normally torsion-free if
and only if the graph is bipartite
\cite{SimisVasconcelosVillarreal1994}.
Further connections between combinatorial properties of
hypergraphs and algebraic properties of monomial ideals
have been investigated in the literature. In particular,
Hochst\"attler and Nasernejad studied a classification of
Mengerian $4$-uniform hypergraphs derived from graphs
\cite{HochstattlerNasernejad2024}.
Subsequently, various methods for constructing normally
torsion-free monomial ideals were developed using monomial
operators such as expansion, localization, and deletion
\cite{SayedsadeghiNasernejad2018}.
Further investigations have explored classes of normally
and nearly normally torsion-free monomial ideals
\cite{NasernejadEtAl2022}.
More recently, Nasernejad, Crispin Qui\~nonez, and
Hochst\"attler studied normally torsion-free square-free
monomial ideals, focusing on associated primes of their
powers and the structure of square-free monomial ideals
that are minimally not normally torsion-free
\cite{NasernejadCrispinQuinonezHochstattler2025}.

A finite criterion for normally torsion-freeness is therefore a bound on the
number of initial equalities $I^t=I^{(t)}$ that must be checked. Hà and Morey  
observed that, if the Conforti--Cornuéjols conjecture holds, then it is enough
to check these equalities for
$t\leq\lceil(n+1)/2\rceil$; see \cite[Remark~4.8]{HaMorey2010}.
Montaño and Núñez-Betancourt subsequently proved the unconditional bound
$t\leq\lceil\mu(I)/2\rceil$, where $\mu(I)$ is the minimal number of
monomial generators of $I$; see \cite[Theorem~4.8]{MontanoNunezBetancourt2021}.

The main aim of  this paper is to give  a rank-sensitive criterion that yields both bounds as immediate
consequences. Write the minimal monomial generators of $I$ as
\[
 G(I)=\{x^{\av_1},\ldots,x^{\av_m}\},
 \qquad \av_j\in\{0,1\}^n,
\]
and let $A$ be the $n\times m$ matrix whose $j$th column is $\av_j$.
Let $\overline A$ denote its reduction modulo $2$, and set
\[
 \widetilde A=
 \begin{pmatrix}
  \overline A\\
  \one^{\mathsf T}
 \end{pmatrix}\in\operatorname{Mat}_{n+1,m}(\Ftwo),
 \qquad
 r(I)=\rank_{\Ftwo}(\widetilde A),
 \qquad
 N(I)=\left\lceil\frac{r(I)}2\right\rceil.
\]
The main result is the following.

\begin{theorem}\label{thm:main}
Let $I\subset R$ be a nonzero proper square-free monomial ideal. If
\[
 I^t=I^{(t)}\qquad\text{for }1\leq t\leq N(I),
\]
then
\[
 I^t=I^{(t)}\qquad\text{for every }t\geq1.
\]
Consequently, $I$ is normally torsion-free.
\end{theorem}

Since $1\leq r(I)\leq\min\{n+1,\mu(I)\}$, Theorem~\ref{thm:main} is at least
as strong as both of the preceding numerical bounds. In particular, it
removes the conditional hypothesis from the dimension bound mentioned by
Hà and Morey.

%%%%%%%%%%%%%%%%%%%%%%%%%%%%%%%%%%%%%%%%

\section{A rounding lemma}

Throughout this paper, we use
$\mathbb{N}=\{0,1,2,\ldots\}$. For a vector $\vv=(v_1,\ldots,v_n)\in\N^n$, write
\[
 H(\vv)=\left(\left\lceil\frac{v_1}{2}\right\rceil,
 \ldots,\left\lceil\frac{v_n}{2}\right\rceil\right),
\]
where the ceiling is taken coordinatewise.

%%%%%%%%%%%%%%%%%%%%%%%%%%%%%%%%%%%%%%%%%%

\begin{lemma}\label{lem:rounding}
Assume that $I^t=I^{(t)}$ for every $1\leq t\leq N(I)$. Let
$g_1,\ldots,g_q$ be a list of minimal monomial generators of $I$, where
repetitions are allowed, and write $g_j=x^{\vv_j}$ with
$\vv_j\in\{0,1\}^n$. If $\vv=\vv_1+\cdots+\vv_q$, then
\[
 x^{H(\vv)}\in I^{\lceil q/2\rceil}.
\]
\end{lemma}

\begin{proof}
We argue by induction on $q$. If $q=1$, then $H(\vv_1)=\vv_1$, since
$\vv_1$ is a $0$--$1$ vector, and the assertion follows.

Set $s=\lceil q/2\rceil$ and suppose first that $s\leq N(I)$. Every
minimal prime of a square-free monomial ideal is generated by a subset of
the variables. Thus, if
$\mathfrak p=(x_i:i\in C)\in\Min(I)$, each $g_j$ belongs to
$\mathfrak p$, and hence
\[
 \sum_{i\in C}(\vv_j)_i\geq1
 \qquad\text{for }j=1,\ldots,q.
\]
Summing over $j$ yields that $\sum_{i\in C}v_i\geq q.$ It follows that
\[
 \sum_{i\in C}H(\vv)_i
 \geq \left\lceil\frac12\sum_{i\in C}v_i\right\rceil
 \geq \left\lceil\frac q2\right\rceil=s.
\]
Consequently, $x^{H(\vv)}\in\mathfrak p^s$ for every
$\mathfrak p\in\Min(I)$, so  $ x^{H(\vv)}\in I^{(s)}=I^s,$  where the equality follows from the hypothesis.

We may therefore assume that $s>N(I).$ If $q$ is even, then $q=2s$.
Applying the induction hypothesis to $g_1,\ldots,g_{q-1}$ yields that
\[
 x^{H(\vv-\vv_q)}\in I^s.
\]
Since $H(\vv-\vv_q)\leq H(\vv)$ coordinatewise, the monomial
$x^{H(\vv-\vv_q)}$ divides $x^{H(\vv)}$. Hence
$x^{H(\vv)}\in I^s$.

It remains to consider the case $q=2s-1$. The inequality
$s>N(I)=\lceil r(I)/2\rceil$ implies $q>r(I)$. Consider the $q$
columns of $\widetilde A$ corresponding to the list
$g_1,\ldots,g_q$; repeated generators give repeated columns. Since
$q>r(I)$, these columns are linearly dependent over $\Ftwo$.
Therefore, there is a nonempty subset $S\subseteq\{1,\ldots,q\}$ such
that
\[
 \sum_{j\in S}(\overline{\vv_j},1)=0
 \quad\text{in }\Ftwo^{n+1}.
\]
In particular, $|S|$ is even and the vector $\uu=\sum_{j\in S}\vv_j$
has only even coordinates. Since $q$ is odd, $S$ is a proper subset.
Thus both $S$ and its complement are nonempty. Write $|S|=2k$.
By the induction hypothesis, applied separately to the two sublists,
\[
 x^{\uu/2}\in I^k
 \qquad\text{and}\qquad
 x^{H(\vv-\uu)}\in I^{\lceil(q-2k)/2\rceil}=I^{s-k}.
\]
Because $\uu$ has even coordinates, we can deduce that 
\[
 H(\vv)=\frac{\uu}{2}+H(\vv-\uu).
\]
Multiplying the two monomials above gives that 
$x^{H(\vv)}\in I^s$, completing the induction.
\end{proof}

%%%%%%%%%%%%%%%%%%%%%%%%%%%%%%%%%%%%%%%%%

\begin{corollary}\label{cor:halving}
Under the hypotheses of Lemma~\ref{lem:rounding}, for every
$q\geq0$ and every $\av\in\N^n$,
\[
 x^{2\av}\in I^{2q+1}\quad\Longrightarrow\quad
 x^{\av}\in I^{q+1}.
\]
\end{corollary}

\begin{proof}
Suppose that $x^{2\av}\in I^{2q+1}$. Then there is a product of
$2q+1$ minimal monomial generators of $I$ that divides $x^{2\av}$.
Let $\vv$ be the sum of their exponent vectors. Thus
$\vv\leq2\av$ coordinatewise. By Lemma~\ref{lem:rounding}, we get 
\[
 x^{H(\vv)}\in I^{\lceil(2q+1)/2\rceil}=I^{q+1}.
\]
Moreover, $H(\vv)\leq\av$ coordinatewise, so $x^{H(\vv)}$ divides
$x^{\av}$. Since $I^{q+1}$ is an ideal, we obtain $x^{\av}\in I^{q+1}$, as claimed. 
\end{proof}

\section{Proof of the main theorem}

We use the splitting criterion of Montaño and Núñez-Betancourt
\cite[Theorem~4.5]{MontanoNunezBetancourt2021}. For completeness, recall
that
\[
 R^{1/2}=K[x_1^{1/2},\ldots,x_n^{1/2}],
\]
and, for a monomial ideal $J\subseteq R$, $J^{1/2}$ denotes the ideal of
$R^{1/2}$ generated by $f^{1/2}$ as $f$ ranges over the monomials in $J$.
The $R$-linear map $\Phi_2^R:R^{1/2}\to R$ is defined on monomials by
\[
 \Phi_2^R(x^{\vv/2})=
 \begin{cases}
  x^{\vv/2},&\vv\equiv0\pmod2,\\
  0,&\text{otherwise}.
 \end{cases}
\]
Here the congruence is coordinatewise. Theorem~4.5 of
\cite{MontanoNunezBetancourt2021} states, in particular, that if
\[
 \Phi_m^R\big((I^{qm+1})^{1/m}\big)\subseteq I^{q+1}
 \qquad\text{for every }q\geq0
\]
for some fixed integer $m>1$, then $I^q=I^{(q)}$ for every $q\geq1$.

\begin{proof}[Proof of Theorem~\ref{thm:main}]
By Corollary~\ref{cor:halving}, for every $q\geq0$, we have
\[
 x^{2\av}\in I^{2q+1}\quad\Longrightarrow\quad
 x^{\av}\in I^{q+1}.
\]
We claim that
\begin{equation}\label{eq:phi-inclusion}
 \Phi_2^R\big((I^{2q+1})^{1/2}\big)\subseteq I^{q+1}
 \qquad\text{for every }q\geq0.
\end{equation}
Indeed, every monomial in $(I^{2q+1})^{1/2}$ has the form
$x^{\vv/2}$ with $x^{\vv}\in I^{2q+1}$. If at least one coordinate of
$\vv$ is odd, its image under $\Phi_2^R$ is zero. Otherwise
$\vv=2\av$ for some $\av\in\N^n$, and the preceding implication gives that 
$x^{\av}\in I^{q+1}$. Thus the image of every monomial generator of
$(I^{2q+1})^{1/2}$ belongs to $I^{q+1}$, proving
\eqref{eq:phi-inclusion} by $R$-linearity.
 
Now apply \cite[Theorem~4.5]{MontanoNunezBetancourt2021} with $m=2$.
It follows that $I^q=I^{(q)}$ for every $q\geq1$. Hence $I$ is normally
torsion-free by \cite[Theorem~1.4.6]{HerzogHibi2011}.
\end{proof}

%%%%%%%%%%%%%%%%%%%%%%%%%%%%%%%%%%%%%%%%%%%%%%%%%

The following corollary establishes unconditionally the finite-test criterion proposed by Hà and Morey in \cite[Remark 4.8]{HaMorey2010}, without assuming the validity of the Conforti--Cornuéjols conjecture.

\begin{corollary}\label{cor:dimension}
Let $I\subset K[x_1,\ldots,x_n]$ be a nonzero proper square-free
monomial ideal. If
\[
 I^t=I^{(t)}\qquad\text{for }1\leq t\leq
 \left\lceil\frac{n+1}{2}\right\rceil,
\]
then $I$ is normally torsion-free.
\end{corollary}

\begin{proof}
The matrix $\widetilde A$ has $n+1$ rows, so
$r(I)\leq n+1$. Thus
$N(I)=\lceil r(I)/2\rceil\leq\lceil(n+1)/2\rceil$, and the result
follows from Theorem~\ref{thm:main}.
\end{proof}

\begin{remark}
Since $\widetilde A$ has $\mu(I)$ columns, we also have
$r(I)\leq\mu(I)$. Hence
\[
 N(I)\leq
 \min\left\{\left\lceil\frac{n+1}{2}\right\rceil,
                  \left\lceil\frac{\mu(I)}{2}\right\rceil\right\}.
\]
In particular, Theorem~\ref{thm:main} refines the bound of
\cite[Theorem~4.8]{MontanoNunezBetancourt2021}.
\end{remark}

%%%%%%%%%%%%%%%%%%%%%%%%%%%%%%%%%%%%%%%%%%%%%
%%%%%%%%%%%%%%%%%%%%%%%%%%%%%%%%%%%%%%%%%%%%%

The following example illustrates the effectiveness of our rank-sensitive bound in the setting of uniform hypergraphs. In particular, it shows that the new bound can be substantially smaller than both the dimension-based bound and the generator-number bound, thereby reducing the number of powers that need to be checked to establish normally  torsion-freeness.

\begin{example} \em
Let $R=K[u_1,u_2,u_3,u_4,y_1,\ldots,y_4,z_1,\ldots,z_4]$  and consider the square-free monomial ideal
$$
I=(u_1u_2u_3u_4y_i z_j:
1\leq i,j\leq4).
$$
This ideal is the edge ideal of a \(6\)-uniform hypergraph
with \(12\) vertices and \(16\) edges. Clearly,
$n=12$ and $\mu(I)=16.$

The rows of the exponent matrix corresponding to
\(y_1,\ldots,y_4,z_1,\ldots,z_4\) form the incidence
matrix of \(K_{4,4}\), which has rank \(7\) over
\(\mathbb F_2\). Moreover, each of the four rows
corresponding to \(u_1,\ldots,u_4\), as well as the
appended row of ones, belongs to the row space of
this incidence matrix. Consequently, $r(I)=7.$ 
Thus, our bound gives that 
\[
N(I)=\left\lceil\frac{7}{2}\right\rceil=4.
\]
On the other hand, the bounds of Hà--Morey and
Montaño--Núñez-Betancourt yield
\[
\left\lceil\frac{n+1}{2}\right\rceil=7
\qquad\text{and}\qquad
\left\lceil\frac{\mu(I)}{2}\right\rceil=8.
\]
Hence, in this example, our criterion substantially
improves both previously known bounds.
\end{example}

%%%%%%%%%%%%%%%%%%%%%%%%%%%%%%%%%%%%%%%%%%%%%%
%%%%%%%%%%%%%%%%%%%%%%%%%%%%%%%%%%%%%%%%%%%%%%

 \bigskip
\noindent\textbf{Data availability statement}\\
Data sharing is not applicable to this article as no datasets were generated or analysed during the current study.

\bigskip
\noindent\textbf{Disclosure statement}\\
The authors declare no financial or non-financial competing interests.  

\bigskip
\noindent\textbf{AI Declaration}\\
The authors declare that generative artificial intelligence (GAI) tools were used to assist with language editing, proofreading, and improving the grammar and readability of the manuscript.  The authors take full responsibility for the mathematical results, the correctness of the proofs, and the entire content of the manuscript. 

\bigskip
\noindent\textbf{ORCID}\\
Mehrdad Nasernejad:~~0000-0003-1073-1934\\
Jonathan T. Toledo:~~0000-0003-3274-1367

%===============================================================
%===============================================================

%%%%%%%%%%%%%%%%%%%%%%%%%%%%%%%%%%%%%%%%%%%%%%%%%%%%%
%%%%%%%%%%%%%%%%%%%%%%%%%%%%%%%%%%%%%%%%%%%%%%%%%%%%%


\bigskip

\begin{thebibliography}{99}

\bibitem{HaMorey2010}
H.~T.~H\`a and S.~Morey,
\emph{Embedded associated primes of powers of square-free monomial ideals},
J. Pure Appl. Algebra \textbf{214} (2010), no.~4, 301--308.
\url{https://doi.org/10.1016/j.jpaa.2009.05.002}.

\bibitem{HerzogHibi2011}
J.~Herzog and T.~Hibi,
\emph{Monomial Ideals},
Graduate Texts in Mathematics, vol.~260, Springer, London, 2011.
\url{https://doi.org/10.1007/978-0-85729-106-6}.

\bibitem{HochstattlerNasernejad2024}
W.~Hochst\"attler and M.~Nasernejad,
\emph{A classification of Mengerian $4$-uniform hypergraphs
derived from graphs},
Ars Combin. \textbf{161} (2024), 49--59.
\url{https://doi.org/10.61091/ars161-04}.

\bibitem{MontanoNunezBetancourt2021}
J.~Monta\~no and L.~N\'u\~nez-Betancourt,
\emph{Splittings and symbolic powers of square-free monomial ideals},
Int. Math. Res. Not. IMRN \textbf{2021} (2021), no.~3, 2304--2320.
\url{https://doi.org/10.1093/imrn/rnz138}.

\bibitem{NasernejadCrispinQuinonezHochstattler2025}
M.~Nasernejad, V.~Crispin Qui\~nonez, and W.~Hochst\"attler,
\emph{On the normally torsion-freeness of square-free monomial ideals},
J. Algebra Appl. \textbf{24} (2025), no.~12, Article 2550283.
\url{https://doi.org/10.1142/S0219498825502834}.

\bibitem{NasernejadEtAl2022}
M.~Nasernejad, A.~A.~Qureshi, K.~Khashyarmanesh, and L.~G.~Roberts,
\emph{Classes of normally and nearly normally torsion-free monomial ideals},
Commun. Algebra \textbf{50} (2022), no.~9, 3715--3733.
\url{https://doi.org/10.1080/00927872.2022.2042546}.

\bibitem{SayedsadeghiNasernejad2018}
M.~Sayedsadeghi and M.~Nasernejad,
\emph{Normally torsion-freeness of monomial ideals under monomial operators},
Commun. Algebra \textbf{46} (2018), no.~12, 5447--5459.
\url{https://doi.org/10.1080/00927872.2018.1469029}.

\bibitem{SimisVasconcelosVillarreal1994}
A.~Simis, W.~V.~Vasconcelos, and R.~H.~Villarreal,
\emph{On the ideal theory of graphs},
J. Algebra \textbf{167} (1994), no.~2, 389--416.
\url{https://doi.org/10.1006/jabr.1994.1192}.

\end{thebibliography}
\end{document}